\documentclass[reqno,a4paper,12pt]{amsart}
\usepackage{amssymb,enumerate}
\usepackage{a4wide}

\usepackage{accents}

\usepackage[shortlabels]{enumitem}

\usepackage{showlabels}
\usepackage{amssymb, amsthm, cleveref }

\def\comment#1{{}}

\def\spann<#1>{\left\langle#1\right\rangle}
\newtheorem{thm}{Theorem}[section]

\theoremstyle{objective}

\theoremstyle{remark}

\newcommand{\Nd}{\accentset{\scriptscriptstyle\bullet}{\mathbf{N}}}
\newcommand{\Mu}{{\mathbf{Multi}}}

\newcommand{\Sim}{\mathbf {sim}}
\newcommand{\Hom}{\mathrm {Hom}}
\newcommand{\Ind}{\mathrm {Ind}}
\newcommand{\End}{\mathrm {End}}

\newcommand{\bB}{{\mathbf B}}

\newcommand{\bG}{{\mathbf G}}

\newcommand{\bU}{{\mathbf U}}
\newcommand{\bL}{{\mathbf L}}

\newcommand{\bM}{{\mathbf M}}

\newcommand{\bP}{{\mathbf P}}

\newcommand{\bT}{{\mathbf T}}

\newcommand{\bX}{{\mathbf X}}

\newcommand{\CC}{{\mathbb{C}}}
\newcommand{\FF}{{\mathbb{F}}}

\newcommand{\ZZ}{{\mathbb{Z}}}

\newcommand{\cM}{{\mathcal M}}

\newcommand{\cO}{{\mathcal O}}

\newcommand{\Res}{\operatorname{Res}}

\newcommand{\Id}{\operatorname{Id}}

\newcommand{\Irr}{\operatorname{Irr}}

\newcommand{\GL}{\operatorname{GL}}
\newcommand{\SL}{\operatorname{SL}}

\def\Irr{{\rm Irr}}

\def\Res{{\rm Res}}

\def\GL{{\rm GL}}
\def\SL{{\rm SL}}

\def\bG {{\bf G}}

\begin{document} 
	
	\title{Jon Alperin and his conjecture: memories and remarks.}
	
	\author{Marc Cabanes}
	
	\address{IMJ-PRG,  Place Aur\'elie Nemours, 75013 Paris, France}
	
	\email{cabanes@imj-prg.fr}

	\makeatletter
	\@namedef{subjclassname@2020}{\textup{2020} Mathematics Subject Classification}
	\makeatother
	
	
	\begin{abstract}
	After recalling some memories of the early days of Jon Alperin's weight conjecture, we give a new shorter proof of Dipper's result on vertices of simple modules for split BN-pairs in defining characteristic. A third section explores some questions related to the condition on generating tuples introduced in the recent proof of the weight conjecture by OpenAI.
	\end{abstract}

	\maketitle

\section{Remembering Jon Alperin and his conjecture}
In the Fall of 1981 I started a Th\`ese (called PhD in the USA but a smaller affair in
France at the time) under Michel Brou\'e in Paris. Michel gave me a preprint by
Steve Smith (Chicago) showing a beautiful result on simple modules for finite groups of
Lie type in the defining characteristic and their fixed point under radicals
of parabolic subgroups.

My mission was to make it more general, nicer maybe. When it was done a
couple of months later in 1982 he told me about a recent conjecture by Jon
Alperin (also Chicago).

One takes $G$ a finite group, $p$ a prime integer and $k$ an algebraically closed field of characteristic~$p$. The
conjecture, which had no name, asks for associating bijectively to any simple
$kG$-module $S$ (all modules are up to isomorphism) a $G$-conjugacy class of pairs
$(Q,S')$ where $Q$ is a $p$-subgroup of $G$ and $S'$ is a simple projective
$k\textbf{N}_G(Q)/Q$-module.

I quickly checked that it was possible for those groups of Lie type (called
Chevalley groups at the time) in characteristic~$p$. There was even a
relation with Smith's theorem since we can take $S'=S^Q$, the fixed point
subspace. Probably Michel was suspecting this kind of relation between the two
subjects but I was writing my dissertation with a feeling of discovering
everything by myself. Jon visited us in June of 1982 and gave me a
counter-example of a simple $kG$-module whose restriction
to a Levi subgroup is not semi-simple.

I was impressed by his command of all sorts of examples of groups, subgroups,
representations. Was he aware of evidence of his conjecture beyond small
ranks, for instance in the case of $\mathrm{GL}_n$? He did not give that impression at the time. Or perhaps Michel had passed the conjecture on to me before Jon had looked beyond small examples.

 I
saw Jon again in Ottawa at the ICRA of 1984 and he told me that he had just
checked his conjecture for symmetric groups. He did not circulate a preprint and said little about the proof. Years later we
would get his paper with Paul Fong [AF90] also doing the case of $\mathrm{GL}$ in
transversal characteristic. There, no bijection was clear.

An immediate reformulation of the conjecture is to look for a bijection
between the simple $kG$-modules and the indecomposable $kG$-modules with
simple Green correspondent. Lluis Puig had shown me that the latter are direct
summands of the permutation module $\Ind_U^G k$ with regard to a
Sylow $p$-subgroup $U$ of~$G$. In the case of groups of Lie type of
characteristic~$p$ one has a decomposition
\[
\Ind_U^G k = Y_1\oplus\cdots\oplus Y_l
\]
where the $Y_i$ are indecomposable and have simple heads $Y_i/J(kG)Y_i$ in
bijection with simple $kG$-modules, whose number is $l=l(G)$. The $Y_i$'s also have simple Green correspondents (see [C88, Cor. 5]). It could
hardly be simpler. {All that is a consequence of the Green--Sawada
	theory of those modules, where the self-injectivity of the modular Hecke
	algebra $\End_{kG}(\Ind_U^G k)$ is key, see [G78], [T79].}

When I visited Chicago in 1985, I remember explaining to Steve Smith the proof (by Puig) that these indecomposables with simple Green correspondent should be looked for in $\Ind_U^G k$. It was an entirely oral account that must have been quite awkward, but I can still see the ever-enthusiastic Steve telling Jon ``Marc just told me how this can be done!'' Jon clearly found his own proof later, as his paper shows. To give another idea of the excitement around the conjecture:  Jon came to Paris and gave a course based on notes that he was about to publish as a book [A86]. On that occasion he wrote his conjecture on the blackboard, encouraging the young attendees to tackle a problem he considered worthy of a Fields medal. This is essentially all I can recall about Jon and his conjecture.

Jon finally published his conjecture [A87] in the proceedings of the 1986 Arcata conference. The delay looks a lot
like the one between McKay's first sketch of his conjecture and the final
version --- also by Jon [A76]. The
conjecture was now called the \emph{weight}
conjecture and had a version with blocks preserved. Curiously, when he redoes
the bijection for groups of Lie type in characteristic $p$, his bijection {doesn't}
preserve $p$-blocks.

The term \textit{weight} obviously relates to the {checking} in defining characteristic.
A simple $kG$-module ($G$ the group of points over $\FF_q$ of some reductive group~$\bG$) is associated to a
weight on the maximal torus of $\bG$ with values on fundamental coroots being integers belonging to the interval $[0,q-1]$. One checks Alperin's conjecture by associating the pair $(Q,S')$ such that $\textbf{N}_G(Q)/Q$ is the Levi subgroup corresponding to
the roots where the values are $q-1$, and $S'$ is a Steinberg module (whose
weight has all values $=q-1$). Again, this is very suggestive for that case, but it's difficult to
find something similar even for symmetric groups. Some authors would forget about the weight aspect and
call the conjecture simply ``the Alperin conjecture'', see for instance [B]. 

At the end of [A87], Jon mentions a new approach by Geoffrey Robinson. Indeed I also remember a day in 1986 where Geoff had come to Montrouge where the Groupes Finis team was based at the time. That morning, Michel was busy with some administrative task, but Geoff was impatient to share a new idea. So he explained to me alone a reformulation he and Kn\"orr had of Jon's conjecture in terms of curious alternating sums indexed by chains of subgroups. He mentioned the possibility of choosing among various families of chains. We tried what it would give with my favorite chains, namely $p$-radical subgroups in groups of Lie type, and his formula checked out perfectly. 

The main innovation of that approach remains to apply a sort of M\"obius inversion to Brauer's formula $$k(B)=\sum_u l(b_u)$$ which is in all the books explaining Brauer's 2nd Main Theorem, see {[NT, Th. 5.4.13], [Na, Th. 5.12]}. Forty years later, I still see that as an incredible twist on this venerable formula.

With the new approach by Kn\"orr--Robinson followed by Dade's conjecture, the
focus changed completely.

In the 90's Jon became known as the one proclaiming that representation
theory of finite groups is Lie theory or should model itself on it, see [A90]. The outcome of the classification of finite simple groups (CFSG) certainly makes Lie groups as models for finite groups. Having recently used a lot the CFSG myself, I will certainly not disagree with Jon's slogan. But I also see that idea as an invitation to emulate his insatiable curiosity for subjects neighboring the ones he was working on. In the same Arcata volume as [A87] he has another paper proclaiming "Cohomology is representation theory".

 I met Jon again a couple of times, especially at CIRM
Luminy during a conference in 1994. We made a walk among the barren hills around CIRM overlooking the Mediterranean. He was 
always the same witty person, curious of many things, asking questions on many subjects. I travelled a lot less during the next decade and then it was him travelling less, even within the USA, so it could be the last time we interacted.

In the next sections I do a little mathematics on two questions related to
Alperin's conjecture but ``outside it'' as we will see.

\section*{II.\quad Vertices of simple modules in the defining characteristic}

In its original version, Alperin's conjecture is strongly about associating a $p$-subgroup to a simple $G$-module in characteristic $p$. The works of Brauer and Green do associate $p$-subgroups of $G$ to blocks and indecomposable modules, respectively, in characteristic $p$. They are the defect group and the Green vertex. But the $p$-subgroup that Alperin's conjecture is asking for can't be those in general, though it is the case for $p$-solvable groups thanks to Okuyama's work, see [O81] and the comments in [M13], [Ba97]. 
Continuing with the theme of our introduction, if $G$ is a group of Lie type in characteristic $p$, then the pairs $(Q,S')$ have to be such that $\textbf{N}_G(Q)$ ranges over the full set of parabolic subgroups. On the other hand, when $G$ has simple type the defect $p$-groups are $1$ or a Sylow, by a theorem of Humphreys (see [CE, Th. 6.18]), while it is a theorem of Dipper that the vertices of simple modules in characteristic $p$ are also $1$ or Sylow, see [D80], [D83]. This is the latter result (that also implies Humphreys' result about defect groups) that I want to establish below with a short proof. This proof uses Smith's theorem about fixed points in simple modules and a related property of direct summands dating back to my Th\`ese.

Let $\bG$ be a reductive group over $\overline{\FF}_p=k$ with $\bT\le\bB=\bU\rtimes \bT$ a maximal torus
and Borel subgroup. We denote by $\Delta\subseteq\Phi(\bG,\bT)$ the basis and
the root system. The root subgroups are denoted by $\mathbf{X}_\alpha$ for
$\alpha\in\Phi(\bG,\bT)$. We assume for simplification that there is a Frobenius endomorphism
$F\colon\bG\to\bG$ stabilizing each $\mathbf{X}_\alpha$, so that $\bG^F$ has
a $BN$-pair with the same roots and fundamental roots.

 Parabolic subgroups containing $\bB$, parametrized by subsets of $\Delta$, have a semi-direct decomposition $\bP_I=\bU_I\rtimes\bL_I$
for $I\subseteq\Delta$, where $\bU_I$ is the unipotent radical of $\bP_I$ and $\bL_I$ is the standard Levi subgroup, again a reductive group with the same maximal torus and a root system with basis $I$.

Then we recall the main results on $\Sim(k\bG^F)$, see [CE, Th. 6.12].

\begin{thm}\label{param}
	{Keep $\bG^F$ as above. }
	\begin{enumerate}
		\item[(i)] $\Sim(k\bG^F)\longleftrightarrow$ admissible pairs
		$(\lambda,I)$, where $$\lambda\in\Hom(\bT^F,k^\times)\  \text{and}\ \ 
		I\subseteq\Delta(\lambda):=\{\delta\in\Delta \;;\;
		\lambda\bigl(\bT^F\cap\langle \mathbf{X}_\delta,\mathbf{X}_{-\delta}\rangle\bigr)=1\}.$$
		\item[(ii)] $M(\lambda,I)$ is projective iff $I=\Delta$.
	\end{enumerate}
\end{thm} 

We keep the same notations: $(\lambda,I)$ is admissible, $M(\lambda,I)$ is the associated simple $kG$-module.
The first statement below is Smith's theorem from [S82].
\begin{thm}\label{Smith}
	Let $J\subseteq\Delta$.
	\begin{enumerate}
		\item[(i)] $M(\lambda,I)^{\bU_J^F}$ is a simple $k\bL_J^F$-module whose
		admissible pair with regard to the system $(\Phi_J,J)$ of $\bL_J$ is
		$(\lambda,I\cap J)$.
		\item[(ii)] $M(\lambda,I)^{\bU_J^F}$ is a direct summand of
		$\Res^{\bG^F}_{\bL_J^F}M(\lambda,I)$.
	\end{enumerate}
\end{thm}

Let us assume now that the Dynkin diagram is \textbf{irreducible} and \textbf{simply
	laced}, so that $\textbf{N}_{\bG}(\bT)$ is \emph{transitive} on $\Phi$ and on the set
of the $\mathbf{X}_\alpha$'s.

We give a short proof of Dipper's theorem in that case (untwisted, irreducible, simply
laced). Note that Smith's theorem was not available to Dipper at the time of [D80].

\begin{thm}
	$M(\lambda,I)$ has Green vertex
	\begin{itemize}
		\item $1$ if $I=\Delta$
		
		\item $U:=\bU^F$ if $I\neq\Delta$, and the source can be taken as $\Res^G_U M(\lambda,I)$.
	\end{itemize}
\end{thm} 
	\begin{proof}  We abbreviate $M(\lambda,I)=M$, $\bG^F=G$, $\bX_\alpha^F=X_\alpha$ for $\alpha\in\Phi(\bG,\bT)$, $\bL_{\{\alpha\}}^F=L_\alpha$ for $\alpha\in\Delta$.
		
		Since the cases correspond to $M(\lambda,I)$ being projective or not thanks to Theorem 1.(ii), we just have to check that $M(\lambda,I)$ has vertex $U$ when $I\neq \Delta$.
		
		Note also that $M^U$ is a line (apply for instance \Cref{Smith}(i) with $J=\emptyset$ and $\bL_J^F=\bT^F$ being then abelian). Since the only simple $k  U$-module is the trivial one, this implies that $\Res^G_UM$ has simple socle hence is indecomposable as $k  U$-module. Let $V$ be a vertex of $\Res^G_UM$. This is also a vertex of $M$ since the vertex of an indecomposable $k  G$-module is always the vertex of one of the indecomposable summands of its restriction to a Sylow subgroup (apply [NT, Lem. 4.3.4]).
		
		Case $|\Delta|=1$. The Sylow $p$-group $U$ has then trivial intersection in $G$, so the defect $p$-subgroups in $G$ can be only trivial or the full Sylow $p$-subgroup (see [NT, Th. 5.10.10]), thus giving Humphreys' result mentioned above in that case. Now we get our claim by noting that $U$ is abelian and Kn\"orr's theorem on vertices of simple modules [K79], [L, Cor. 10.3.4] then gives equality with the defect group of the corresponding block.
		
		Assume $|\Delta|\geq 2$ and $I\neq \Delta$. 
		
		 Let us choose $\delta\in\Delta\setminus I$, and let $X$ be a $G$-conjugate of $X_\delta$ such that $X\leq U$. We are going to show that $X\leq V [U,U]$.
		
		By \Cref{Smith}.(ii), $\Res^G_{L_\delta}M$ has a direct summand which is a simple $k  L_\delta$-module associated with the admissible pair $(\lambda,\emptyset)$. By the case $|\Delta|=1$ seen before, this has vertex $X_\delta$ and by the argument used above about $\Res^G_{U}M$, the restriction $\Res^G_{X_\delta}M$ has indeed an indecomposable summand of vertex $X_\delta$. Then $\Res^G_{X}M$ also has an indecomposable direct summand of vertex $X$. Writing $\Res^G_{X}M = \Res^U_{X}(\Res^G_{U}M)$ with $\Res^G_{U}M$ a direct summand of some $\Ind^U_{V}N$ for $N$ a $k  V$-module by definition of the vertex, the classic combination of the Mackey formula with Krull-Schmidt's theorem gives us that each direct summand of $\Res^G_{X}M $ is a direct summand of some $\Ind^X_{X\cap V^u}N'$ for $u\in U$ and some $k  (X\cap V^u)$-module $N'$. But since $\Res^G_{X}M $ has a direct summand of vertex $X$, there must be some $u$ such that $X\cap V^u = X $. Then indeed $X\leq V^u\leq V[U,U]$ as claimed. 
		
		By taking for $X$ some $\textbf{N}_\bG(\bT)^F$-conjugates of $X_\delta$, since all roots have same length and $F$ acts trivially on the Weyl group, one gets that all $X_\alpha$'s with positive $\alpha\in \Phi(\bU,\bT)$ are subgroups of $V[U,U]$. Since they generate $U$, we get $V[U,U]=U$, hence by the fact that the maximal subgroups of the $p$-group $U$ all contain $[U,U]$, our claim that $V=U$.
		
	Concerning the statement about the source when $V=U$, we have seen that $\mathrm{Res}_U^G M$ is indecomposable with vertex $U$, and since $M$ is a direct summand of $\mathrm{Ind}_U^G\mathrm{Res}^G_U M$, $\mathrm{Res}^G_U M$ is the source.	\end{proof}

\section*{III.\quad A remark on the recent proof of Alperin's conjecture}

The recent text [Op26] claiming to prove Alperin's conjecture seems trustable. At least the part about $p$-blocks of finite groups certainly shows that Kn\"orr-Robinson's formulation of the conjecture [KR89] is a consequence of an arithmetic property called ``Uniform divisibility for generating tuples", see (UD4GT) below where $p$ is a fixed prime integer. In [Op26], this property is claimed to be checked by methods of Arithmetic Geometry.
 
 In the same spirit as in the preceding section - closing a door - we briefly explore where property (UD4GT) fails. It is clear from the case of Frobenius groups and non-abelian $p$-groups (see Remark 6 and Theorem 7 below) that the condition $\textbf{O}_p(G)\neq 1$ of [Op26, Th. 3.1] is not sufficient.

For $G$ a finite group, we recall and denote the set of $p$-singular elements as $G_{\overline p}:=G\setminus G_{p'}$. The conjugacy class of $g\in G$ is denoted by $[g]$. For $n\in \ZZ$ we denote $n_p=p^{v_p(n)}$, the largest power of $p$ dividing $n$ when $n\neq 0$, while $0_p=0$.

\medskip

\noindent\textbf{{Definition 4.}} For $G$ a finite group and $p $ a prime, let $\mathbf{Multi}(G)_{\overline p}$ be the set of multisets of $G$-conjugacy classes included in $G_{\overline p}$. For $n\geq 1$, let  $\mathbf{Multi}_n(G)_{\overline p}\subseteq \mathbf{Multi}(G)_{\overline p}$ be the subset of multisets of size $n$.

Let $$N\colon \mathbf{Multi}_n(G)_{\overline p}\to \ZZ,\ \ \ \ \cM\mapsto N(\cM)$$ defined by $N(\cM)$ being the cardinality of \hfill

\smallskip\noindent $\{(x,y,u_1,\dots ,u_n)\in G^{n+2}\mid \cM=\{[u_1],\dots , [u_n]\},\ [x,y]u_1\dots u_n=1,$ and\hfill\break\rightline{$\ \spann<x,y,u_1,\dots ,u_n>=G\}.$}

\bigskip
%

The main result of [Op26] is the following. 

\medskip

\noindent\textbf{{Theorem 5.}} ([Op26, Th. 3.1]) \textit{Let $G$ be a finite group, $p $ a prime and assume $\mathbf{O}_p(G)=1$. Then,} 
	\hfill\break\noindent  { $$\forall h\geq 1,\ \exists s(h)\geq 1 \textit{\ \ such that\ \ }\  \forall s\geq s(h),\ \  N \big(\mathbf{Multi}_{p^s}(G)_{\overline p}\big)\subseteq p^h\ZZ.\leqno(\textrm{UD4GT})$$}
\medskip

\noindent\textbf{{Remark 6.}}
	Frobenius groups $G$ where the Frobenius kernel $K\neq 1$ is a Sylow $p$-subgroup satisfy $G_{\overline{ p}}\subseteq K$. If in addition $G/K$ is not an abelian group of rank $\leq 2$, then it is clear from Definition~4  that $N(\cM)=0$ for any $\cM\in \mathbf{Multi}(G)_{\overline p}$. So condition (UD4GT) holds for those groups despite having $\mathbf{O}_p(G)=K\neq 1$.
	
	Examples of the above are affine groups $V\rtimes M$ where $V$ is a 2-dimensional vector space over $\FF_p$ ($p\geq 5$) and $M\leq \SL_2(\FF_p)$ is the subgroup of monomial matrices.

\bigskip

We show the following.

\medskip

\noindent\textbf{{Theorem 7.}}
\textit{	Let $G\neq 1$ be a finite $p$-group. Then it satisfies} (\textrm{UD4GT}) \textit{if and only if it is non-abelian.}

	\subsection*{III.1 Abelian $p$-groups}
	
	 We give first a quick proof of the ``only if" in the Theorem above, i.e. we assume that $G$ is an abelian $p$-group. Denote $|G| =  p^a$ with $a\geq 1$, the case $G=1$ being trivial. 
	 
	 First we pick in $G\setminus \{1\}$ a generating set of cardinality $q=p^{a-1}$: Take a subgroup $Z$ of order $p$ and choose an element in each coset of $G/Z$, avoiding 1 in the coset $Z$ itself. 
	  We now have
	$G = \spann<g_1,\dots,g_q >$ with $|\{g_1,\dots,g_q\}|=q$. 
	
	Let $s \geq 2a$ and
	define the multiset
$$
\mathcal{M} =\{ g_1^{(p^{s-a+1})}, \dots , g_q^{(p^{s-a+1})}\}$$
	where $g_i^{(p^{s-a+1})}$ means $g_i$ repeated $p^{s-a+1}$ times, so that $|\cM|=qp^{s-a+1}=p^s$. The elements of $\cM$ are in $G_{\overline{ p}}$ and their product is 1 since the multiplicities are multiples of the exponent of $G$. So any $(x,y,u_1,\dots ,u_{p^s})$ with $\{[u_1],\dots ,[u_{p^s}]\}=\cM$ satisfies $[x,y]u_1\dots u_{p^s}=1$ and $\spann<x,y,u_1,\dots ,u_{p^s}>=G$.

	 \begin{align*}
	\text{Then}\ \ 	N(\mathcal{M}) _p&= |\big\{(x,y,u_1,\dots,u_{p^s})\in G^{2+p^s} \;\big|\;
	\{u_1,\dots,u_{p^s}\} = \mathcal{M}\big\}|_p  \\
		&=\Big(	|G|^2\frac{p^s!}{{(p^{s-a+1}!)}^{p^{a-1}}}\Big)_p =p^{2a}\frac{(p^s!)_p}{({(p^{s-a+1}!)_p})^{p^{a-1}}}\text{}  \\
		&=p^{2a}\cdot p^{\,(p^{s-1} + p^{s-2} + \cdots + 1)
			\;-\; p^{a-1}\,(p^{s-a} + p^{s-a-1} + \cdots + 1)}\ \ \ \text{since} \ \ (pk)!_p=p^k(k!)_p \\
		&=p^{2a+(p^{a-1}-1)/(p-1)}\leq |G|^2p^{|G|} ,
	\end{align*}
	
	the latter a bound independent of $s\geq 2a$. 
	\bigskip
	
\noindent\textbf{{Remark 8.}}
		It is not difficult to generalize the above and show that (UD4GT) fails for all finite abelian groups of order a multiple of $p$.

	\subsection*{III.2 Tuples and central characters}

To prove the other direction of Theorem 7, we use here a couple of ideas already present in the part [Op26, \S 3] dealing with representations of finite groups. The considerations in this subsection hold for any finite group $G$ and a prime $p$.

First, following a suggestion of G. Malle, we show that the definition of $N(\cM)$ can simplify with multisets replaced by tuples. By inclusion-exclusion, we also relate it with a version associated to a subgroup of $G$. For $\bM=(C_1,\dots ,C_n)$ a tuple of conjugacy classes of $G$, let us define $\Nd(\bM)$ as the cardinality of $$\{ (x,y,u_1,\dots ,u_n)\in G^{2}\times C_1\times \cdots \times C_n\mid  [x,y]u_1\dots u_n=1,\ \spann<x,y,u_1,\dots ,u_n>=G \}.$$  


\noindent\textbf{{Lemma 9.}} \textit{Let $\cM$ be a multiset of size $n$ of conjugacy classes of $G$, corresponding to the map $C\mapsto n_C$ from the set of conjugacy classes of $G$ to $\ZZ_{\geq 0}$, with $\sum_C n_C=n$. Then}
\begin{enumerate}[(i)]
	\item \textit{$\Nd(\bM)=\Nd(\bM')$ for any $n$-tuples $\bM$, $\bM'$ of conjugacy classes of $G$ both defining $\cM$;}
	\item \textit{$N(\cM)=\dfrac{n!}{\prod_C n_C!}\,\Nd(\bM)$ for any such $\bM$;}
	\item \textit{$\displaystyle \Nd(\bM)=\sum_{S\subseteq \mathrm{Max}(G)}(-1)^{|S|}\Nd_{I(S)}(\bM)$,}
\end{enumerate}
\textit{where $\mathrm{Max}(G)$ is the set of maximal subgroups of $G$, $I(S):=\bigcap_{H\in S}H$ for $S\subseteq\mathrm{Max}(G)$ (with $I(\emptyset)=G$), and, for $H\leq G$ and $\bM=(C_1,\dots ,C_n)$,}
$$\Nd_H(\bM)=\big|\{(x,y,u_1,\dots ,u_n)\in (H^2\times C_1\times\cdots\times C_n)\cap H^{2+n}\mid [x,y]u_1\dots u_n=1\}\big|.$$

\begin{proof} (ii) follows from (i) by a classical counting argument.

(i) Since $\bM$ and $\bM'$ differ by a permutation of the indices, one may assume that $\bM'$ is obtained from $\bM$ by swapping $i$ and $i+1$. Now the map
$$(x,y,u_1,\dots ,u_i,u_{i+1},\dots )\longmapsto (x,y,u_1,\dots ,u_iu_{i+1}u_i^{-1},u_i,\dots )$$
is clearly a bijection between the sets associated with $\bM$ and $\bM'$, with cardinalities $\Nd(\bM)$ and $\Nd(\bM')$.

(iii) A tuple fails to generate $G$ if and only if it lies in some maximal subgroup, so the formula comes by inclusion--exclusion.
\end{proof}

The above lemma shows that we can now turn to studying the numbers $\Nd$. As in [Op26, \S 3] we use Frobenius' formula expressing the number of commutators yielding a given element in terms of characters. For $H\leq G$ a subgroup of $G$, $\psi\in\Irr(H)$ and $C$ a union of $H$-conjugacy classes of $H$, one denotes
$$\omega_\psi(C)=\psi(1)^{-1}\sum_{h\in C}\psi(h).$$

\noindent\textbf{{Lemma 10.}} \textit{Let $C_1,\dots ,C_n$ be subsets of $H$, all stable under $H$-conjugation. Then
$$\{(x,y,u_1,\dots ,u_n)\in H\times H\times C_1\times\cdots\times C_n\mid [x,y]u_1\dots u_n=1\}$$
has cardinality $|H|\sum_{\psi\in\Irr(H)}\prod_{i=1}^n\omega_\psi(C_i)$.}

\begin{proof} By a well-known formula of Frobenius (see [LS, Th.~14.4.6] or [I, Prob. 3.10]),
$$|\{(x,y)\in H^2\mid [x,y]=h\}|=|H|\sum_{\psi\in\Irr(H)}\frac{\psi(h)}{\psi(1)}.$$
On the other hand, let $\rho\colon\CC H\to\GL_{\psi(1)}(\CC)$ afford $\psi$. Then for $\widehat{C_i}=\sum_{u\in C_i}u\in \mathbf{Z}(\CC H)$, one has $\rho(\widehat{C_i})=\omega_\psi(C_i)\Id_{\psi(1)}$, and applying the above for $h=(u_1\dots u_n)^{-1}$ one gets that the cardinality to compute is the sum over $\psi\in\Irr(H)$ of $|H|\psi(1)^{-1}$ times
$$\sum_{(u_1,\dots ,u_n)\in C_1\times\cdots\times C_n}\psi\big((u_1\dots u_n)^{-1}\big)=\overline{\psi(\widehat{C_n}\dots \widehat{C_1})}=\psi(1)\prod_{i=1}^n\overline{\omega_\psi(C_i)},$$
where the bar means complex conjugation. But this can be removed in the sum over $\psi\in\Irr(H)$ since the result is an integer, being a cardinality. This gives the formula of the lemma.
\end{proof}

\subsection*{III.3 Non-abelian $p$-groups}

We now take $G$ a non-abelian $p$-group and denote $|G|=p^a$.

Let $h\geq 1$, $s\geq 1$ and $\cM\in\Mu_{p^s}(G)_{\overline p}$. We are going to check that $N(\cM)\not\subseteq p^h\ZZ$ contradicts the fact that $G$ is non-abelian as soon as $s$ is big enough. So we now assume that $1\leq N(\cM)_p<p^h$. Let $(n_C)_C$ be the multiplicities of the conjugacy classes of $G$ in $\cM$.

Using the equality $(pk)!_p=p^k(k!)_p$ already mentioned in the abelian case, we get $m_p{p^s\choose m}_p=p^s$ for any $1\leq m\leq p^s$. But for any $C$ the binomial coefficient $ {p^s\choose n_C}$ divides the multinomial coefficient $\frac{p^s!}{\prod_Cn_C!}$ (inclusion of Young subgroups), so Lemma 9(ii) gives $N(\cM)_p(n_C)_p\geq p^s$ for any $n_C\neq 0$ and therefore, given our assumption on $N(\cM)_p$\ ,
$$(n_C)_p\geq p^{s-h+1}\ \ \text{ for any } C \text{ such that } n_C\geq 1.\leqno(*)$$

A first easy case is when all classes present in $\cM$ are central. Then each class is a singleton $\{z_C\}=C$ with $z_C\in\mathbf{Z}(G)$ and
$$N(\cM)=\big|\{(x,y,u_1,\dots ,u_{p^s})\mid \{ u_1,\dots ,u_{p^s}\} =\cM,\ [x,y]\textstyle\prod_C z_C^{n_C}=1,\ \spann<x,y,u_1,\dots ,u_{p^s}>=G\}\big|,$$
but by $(*)$ each $(n_C)_p$ is large enough so that $z_C^{n_C}=1$. Then our $(2+p^s)$-tuple is such that $[x,y]=1$ and $\spann<x,y,\mathbf{Z}(G)>=G$, contradicting our assumption that $G$ is non-abelian. 

Assume now that one of the classes $C$ such that $n_C\geq 1$ is non-central. Choose an ordering $\bM=(C_1,\dots ,C_{p^s})$ of $\cM$, where $C_1$ is that class. We use the formula
$$N(\cM)=\frac{p^s!}{\prod_Cn_C!}\sum_{S\subseteq\mathrm{Max}(G)}(-1)^{|S|}\Nd_{I(S)}(\bM)$$
where $\Nd_{I(S)}(\bM)=|\{(x,y,u_1,\dots ,u_{p^s})\in (I(S)^2\times C_1\times\cdots\times C_{p^s})\cap I(S)^{2+p^s}\mid [x,y]u_1\dots u_{p^s}=1\}|$, see Lemma 9.

Note that, $G$ being a $p$-group, its maximal subgroups are normal and therefore $C\cap I(S)\in\{\emptyset,C\}$ for any conjugacy class $C$ of $G$. So we have $\Nd_{I(S)}(\bM)=0$ unless all $C_i$'s are subsets of $I(S)$. Let us assume that.

We also assume chosen a $p$-modular system $(K,\cO,\mathbf{k})$ in the sense of [B, \S 1.9] with $K$ containing a primitive $|G|$-th root of unity. Then $\mathfrak{p}:=J(\cO)$ satisfies $p\cO=\mathfrak{p}^e$ for some $e\geq 1$, and therefore
$$\mathfrak{p}^m\cap\ZZ\subseteq p^{\lceil m/e\rceil}\ZZ\ \ \text{ for any } m\geq 1.\leqno(**)$$

For each $\psi\in\Irr(I(S))$, $\omega_\psi(C_1)\in\cO$ and, since the $p$-group $I(S)$ has only one $p$-block (see [Na, Prob. 3.1]), $\omega_\psi(C_1)-\omega_1(C_1)=\omega_\psi(C_1)-|C_1|\in\mathfrak{p}$ by [Na, Def. 3.1]. But $C_1$, being non-central in $G$, has order a multiple of $p$, so $\omega_\psi(C_1)\in\mathfrak{p}$ for any $\psi\in\Irr(I(S))$. Then by the formula of Lemma 10 applied to $\Nd_{I(S)}(\bM)$ we get $\Nd_{I(S)}(\bM)\in\mathfrak{p}^{n_{C_1}}$. Using $(*)$ and $(**)$, this gives
$$\Nd_{I(S)}(\bM)_p\geq p^{\lceil p^{s-h+1}/e\rceil}$$
for each $S\subseteq\mathrm{Max}(G)$ such that $\Nd_{I(S)}(\bM)\neq 0$. Then Lemma 9(ii) and (iii) give
$$N(\cM)\in p^{\lceil p^{s-h+1}/e\rceil}\ZZ .$$
Since $e$ is a constant associated to $G$, $p^{s-h+1}/e\geq h$ for $s$ big enough, contradicting $1\leq N(\cM)_p<p^h$. This finishes the proof of Theorem 7. \qed

\end{document}